\documentclass{siamart251216}

\usepackage{amssymb,bm,mathrsfs}
\usepackage{placeins}
\usepackage{cite}
\usepackage{microtype}
\usepackage{xurl}
\usepackage{needspace}

\newsiamremark{remark}{Remark}
\headers{A stabilized empirical interpolation method}{Y. Li, Y. Wang, and G. Zhang}
\title{A stabilized empirical interpolation method}
\author{Yuwen Li\thanks{School of Mathematical Sciences, Zhejiang University,
  866 Yuhangtang Road, Hangzhou, Zhejiang 310058, People's Republic of China\newline
  (\email{liyuwen@zju.edu.cn}, \email{yupengw@zju.edu.cn}, \email{gzzh@zju.edu.cn}).
  \funding{Yuwen Li was supported by the National Natural Science Foundation of China under grant~12471346.}}
  \and Yupeng Wang\footnotemark[1]
  \and Guozhi Zhang\footnotemark[1]}

\begin{document}
\maketitle

\begin{abstract}
We present a stabilized empirical interpolation method (S-EIM) and randomized S-EIM (RS-EIM) for approximating parametrized functions. Compared to classical EIM, S-EIM updates interpolation points through exchanges to guarantee linear Lebesgue constant growth and unconditional convergence under mild decay of dictionary entropy. For analytically parametrized dictionaries, we establish exponential convergence of S-EIM. Meanwhile, RS-EIM achieves the same rate with high probability even when each step uses only one parameter vector drawn uniformly at random. We apply both methods to construct rational neural network trial spaces for solving partial differential equations. Numerical experiments are included to demonstrate the stability, accuracy, and efficiency of the proposed methods.
\end{abstract}



\section{Introduction}\label{sec:introduction}

Parametrized partial differential equations (PDEs) are fundamental mathematical models arising in many engineering and scientific contexts, such as material design, shape optimization, uncertainty quantification, and inverse problems. In these multi-query applications, PDE solutions must be evaluated rapidly for many parameter instances, making repeated runs of high-fidelity finite element or finite difference solvers prohibitively expensive. Consider, for example, the parametrized elliptic boundary value problem
\begin{align}\label{eq:intro-pde}
-\nabla\cdot(a_{\bm\mu}\nabla u_{\bm\mu}) + b_{\bm\mu} u_{\bm\mu} &= f \quad\text{in }\Omega,\\
u_{\bm\mu} &= 0 \quad\text{on }\partial\Omega,\notag
\end{align}
where $\Omega\subset\mathbb{R}^d$ is a bounded domain and $\bm\mu$ belongs to a compact parameter set $\mathcal{P}\subset\mathbb{R}^p$. Reduced basis methods (RBMs) are among the most prominent model reduction techniques for such problems; see, e.g., \cite{HesthavenRozzaStamm2016} and the references therein. However, the offline--online efficiency of RBMs relies on an affine parameter dependence of $a_{\bm\mu}$ and $b_{\bm\mu}$, which is generally unavailable in practice. To overcome this drawback, the empirical interpolation method (EIM) was introduced in \cite{BarraultMadayNguyen2004} to construct affinely separable approximations of nonaffine functions by interpolating them at a small set of spatial points, and has been generalized in many directions; see, e.g., \cite{MadayNguyenPateraPau2009,ChaturantabutSorensen2010,MadayMulaPateraYano2015,MadayMulaTurinici2016}.

Let $\mathbb{D}\subset X:=C(K)$ be a compact dictionary on a compact set $K$. EIM uses the interpolant $\Pi_n:X\to X_n$ both to approximate functions in $\mathbb{D}$ and to select the next basis function. For every $g\in\mathbb{D}$, the residual satisfies
\[
  \operatorname{dist}_X(g,X_n)\leq \|g-\Pi_n g\|_X
  \leq (1+\Lambda_n)\operatorname{dist}_X(g,X_n),
\]
where $\Lambda_n:=\|\Pi_n\|_{X\to X}$ is the Lebesgue constant. A large $\Lambda_n$ can lead EIM to select a function that $X_n$ already approximates well. Existing convergence estimates relate the interpolation error to the Kolmogorov $n$-width \cite{MadayMulaTurinici2016} or to entropy numbers \cite{Li2025EIM,LiSiegel2024}. In both cases, the sharp worst-case bound $\Lambda_n\leq 2^n-1$ for classical EIM \cite[Appendix~A]{MadayNguyenPateraPau2009} can offset the decay of these quantities.
For a fixed subspace on a finite grid, improved interpolation points can be selected by Q-DEIM \cite{DrmacGugercin2016,PeherstorferDrmacGugercin2020}, strong rank-revealing QR \cite{GuEisenstat1996}, or maximum-volume submatrix selection \cite{Goreinov2010GoodSubmatrix,MikhalevOseledets2018}. Selecting points after the basis has been constructed cannot affect the earlier greedy choices. Moreover, the Lebesgue constant for Q-DEIM can still grow exponentially in the worst case.

In this paper, we present a stabilized empirical interpolation method (S-EIM, Algorithm~\ref{alg:stage}) that retains the nestedness of the approximation spaces while allowing the interpolation points to change. At each stage $n$, we apply a maximum-volume point-exchange procedure (Algorithm~\ref{alg:post}) to the cardinal basis $\{h_i\}_{i=1}^n$ of $X_n$. Fix a threshold $\tau>1$. Whenever $|h_j(y)|>\tau$ for some $y\in K$, replacing the $j$th node by $y$ multiplies the determinant modulus of the interpolation matrix by $|h_j(y)|$. Each exchange preserves $X_n$, but the updated interpolant can change the next greedy choice and hence $X_{n+1}$. We prove in Proposition~\ref{prop:termination} that at most $n\log(2\tau n)/\log\tau$ exchanges are needed at stage $n$, yielding the uniform stability bound
\begin{equation}\label{eq:intro-seim-bound}
  \max_{1\leq i\leq n}\|h_i\|_\infty\leq\tau,
  \qquad \Lambda_n\leq\tau n,
\end{equation}
with exactly $n$ interpolation points and no oversampling. This linear bound eliminates the exponential stability factor in the entropy estimate. By Theorem~\ref{thm:seim-entropy}, S-EIM converges uniformly on $\mathbb{D}$ whenever the dyadic entropy numbers of its closed symmetric convex hull $\mathcal{K}_X(\mathbb{D})$ satisfy $\varepsilon_n(\mathcal{K}_X(\mathbb{D}))_X=o(n^{-3})$, without any additional assumptions on the Lebesgue constants.

For a dictionary $\mathbb{D}$ depending analytically on $p$ parameters, Theorem~\ref{thm:seim-holomorphic} gives the exponential convergence rate $E_n\lesssim e^{-cn^{1/p}}$ for S-EIM, where $E_n:=\sup_{g\in\mathbb{D}}\|g-\Pi_n g\|_X$. The proof combines \eqref{eq:intro-seim-bound} with multivariate Chebyshev approximation and a determinant argument \cite{DeVorePetrovaWojtaszczyk2013}.

For a dictionary $\mathbb{D}=\{g_{\bm\mu}:\bm\mu\in\mathcal{P}\}$ with $\mathcal{P}\subset\mathbb{R}^p$, a tensor-grid search in the greedy step of S-EIM requires $q^p$ candidate evaluations for $q$ points per parameter \cite{ParkXuXu2024}. To overcome this bottleneck, inspired by randomized training sets for reduced basis and greedy algorithms \cite{CohenDahmenDeVoreNichols2020,ParkXuXu2024}, we develop randomized S-EIM (RS-EIM). At step $k$, RS-EIM (Algorithm~\ref{alg:rs-eim}) draws $N_k$ candidate parameter vectors uniformly at random from $\mathcal{P}$. All draws are independent. After selecting a basis function, RS-EIM stabilizes the interpolant via Algorithm~\ref{alg:post}. Under the same analyticity assumption, Theorem~\ref{thm:randomized-seim} shows that RS-EIM attains the same rate with probability at least $1-e^{-c_0n}$ for arbitrary batch sizes $N_k\geq 1$. In particular, we may take $N_k=1$ at every step. In this case, RS-EIM draws one parameter vector $\bm\mu_k$ and uses $g_{\bm\mu_k}$ as the next basis function. The multivariate Remez inequality \cite{BrudnyiGanzburg1973} ensures that a positive fraction of the steps yield sufficiently large residuals with high probability. Applying the determinant estimate to these steps and using \eqref{eq:intro-seim-bound} gives the desired bound.

Beyond affinely approximating parametric coefficients, we also apply S-EIM and RS-EIM to construct rational neural network trial spaces for directly solving PDEs. Existing neural network PDE solvers typically train inner and outer parameters jointly by nonconvex gradient descent, as in physics-informed neural networks (PINNs) and the Deep Ritz method \cite{EYu2018DeepRitz,Raissi2019PINN,Samaniego2020CMAME,Boulle2020RationalNN}, draw inner parameters randomly and fix them \cite{RahimiRecht2007RandomFeatures,DongLi2021LocELM,ChenChiEYang2022RFM}, or select neurons greedily for a single target right-hand side \cite{Siegel2023}. In contrast, our EIM-based solver decouples offline neuron selection from online PDE solves: S-EIM or RS-EIM selects the rational neurons offline directly from the dictionary without gradient-descent training, essential boundary conditions are imposed through boundary multipliers \cite{RvachevSheiko1995,Shapiro2007,SukumarSrivastava2022}, and the outer linear coefficients are computed online by Galerkin, least-squares, or variational Newton--Raphson discretizations. Because the inner parameters are selected independently of the load and time step, the resulting trial spaces can be reused across different right-hand sides, initial data, or time levels on the same geometry. We compare accuracy and computational cost with PINNs and, for periodic flow, also compare accuracy with data-driven Fourier neural operators (FNOs) \cite{LiKovachkiAzizzadenesheli2021FNO}.

Throughout this paper, $C>0$ denotes a generic constant independent of $n$ and the functions involved. We write $A\lesssim B$ for $A\leq CB$, $A\simeq B$ for $A\lesssim B\lesssim A$, $\mathbb{N}_+:=\{1,2,\ldots\}$, and $\mathbb{N}_0:=\{0,1,2,\ldots\}$.

The rest of this paper is organized as follows.
In Section~\ref{sec:method}, we present S-EIM, establish its finite exchange complexity and linear Lebesgue bound, and derive convergence estimates in terms of dictionary entropy and analytic parameter dependence. In Section~\ref{sec:randomized-method}, we introduce \mbox{RS-EIM} and prove that it retains the exponential convergence rate of S-EIM with high probability. Section~\ref{sec:applications} is devoted to the construction of rational trial spaces and the EIM-based neural network PDE solvers. Numerical experiments are presented in Section~\ref{sec:numerics}, covering Lebesgue-constant stability, ten-dimensional interpolation and Poisson problems, an L-shaped Poisson problem, two-dimensional incompressible Navier--Stokes flows, and three-dimensional compressible Neo--Hookean hyperelasticity. Finally, concluding remarks are given in Section~\ref{sec:conclusion}.

\section{Stabilized empirical interpolation}\label{sec:method}

\subsection{Classical EIM and point-exchange stabilization}\label{sec:setting}\label{sec:determinant}\label{sec:algorithms}

Let $K$ be a compact set on which the interpolation nodes are selected, e.g., $K=\overline{\Omega}$ or a finite grid $K=\Sigma$. Let $X=C(K)$ be equipped with the uniform norm $\|v\|_\infty:=\max_{x\in K}|v(x)|$. For an $n$-dimensional subspace $X_n\subset X$ with basis $\phi_1,\ldots,\phi_n$ and nodes $x_1,\ldots,x_n\in K$ unisolvent on $X_n$, i.e., $B:=(\phi_j(x_i))_{1\leq i,j\leq n}$ is nonsingular, the cardinal basis $(h_1,\ldots,h_n):=(\phi_1,\ldots,\phi_n)B^{-1}$ satisfies $h_i(x_j)=\delta_{ij}$ and defines the empirical interpolation operator
\begin{equation}\label{eq:interpolant}
\Pi_n f = f(x_1)h_1 + \cdots + f(x_n)h_n, \qquad f\in X,
\end{equation}
with the Lebesgue constant
\begin{equation}\label{eq:lebesgue}
\Lambda_n = \|\Pi_n\| \leq\widetilde\Lambda_n:=\sup_{x\in K}\sum_{i=1}^n |h_i(x)| \leq n\max_{1\leq i\leq n}\|h_i\|_\infty.
\end{equation}
Given a compact dictionary $\mathbb{D}\subset X$, e.g., $\{a_{\bm\mu}:\bm\mu\in\mathcal{P}\}$ or $\{b_{\bm\mu}:\bm\mu\in\mathcal{P}\}$ in \eqref{eq:intro-pde}, classical EIM \cite{BarraultMadayNguyen2004,MadayNguyenPateraPau2009} starts from $X_0=\{0\}$ and $\Pi_0=0$, and at step $n$ selects
\begin{align*}
  f_n\in\arg\max_{f\in\mathbb{D}}\|f-\Pi_{n-1}f\|_\infty, \qquad
  r_n := f_n - \Pi_{n-1}f_n, \qquad
  x_n\in\arg\max_{x\in K}|r_n(x)|,
\end{align*}
and sets $X_n:=\operatorname{span}\{f_1,\ldots,f_n\}$. The interpolation error is denoted by
\begin{equation}\label{eq:eim-error}
E_n := E_n(\mathbb{D})_X := \sup_{f\in\mathbb{D}}\|f-\Pi_n f\|_X.
\end{equation}

Classical EIM keeps both the spaces and the node sets nested. Its Lebesgue constant satisfies the sharp bound \cite[Appendix~A]{MadayNguyenPateraPau2009}
\begin{equation}\label{eq:exp-bound}
\Lambda_n \leq 2^n - 1.
\end{equation}
This exponential bound can limit convergence estimates \cite{MadayMulaTurinici2016,Li2025EIM,LiWang2026PODGreedy}. By \eqref{eq:lebesgue}, it suffices to bound $\max_i\|h_i\|_\infty$ uniformly to obtain $\Lambda_n=O(n)$. Algorithm~\ref{alg:post} does so by exchanging nodes while keeping $X_n$ fixed.

\begin{algorithm}[!t]
\caption{Point Exchange Stabilized Method}\label{alg:post}
\setlength{\parindent}{0pt}
\setlength{\parskip}{1pt}
\setlength{\abovedisplayskip}{6pt plus 2pt minus 2pt}
\setlength{\belowdisplayskip}{6pt plus 2pt minus 2pt}
Input: cardinal basis $\left\{h_i\right\}_{i=1}^n$, unisolvent nodes $\left\{x_i\right\}_{i=1}^n\subset K$, and a threshold $\tau>1$;\par
\textbf{While} $\max_{1\leq i\leq n}\|h_i\|_\infty > \tau$\par
\hangindent=2em\hangafter=0 Step 1: select $j\in\{1,\ldots,n\}$ and $y_j\in K$ such that
\[
|h_j(y_j)| = \max_{1\leq i\leq n}\max_{y\in K}|h_i(y)|;
\]
\par\hangindent=2em\hangafter=0 Step 2: let
\[
\begin{aligned}
&\widehat h_j := h_j/h_j(y_j),\\
&\widehat h_i := h_i - h_i(y_j)\widehat h_j,\quad i\neq j;
\end{aligned}
\]
\par\hangindent=2em\hangafter=0 Step 3: set $(h_1,\ldots,h_n):=(\widehat h_1,\ldots,\widehat h_n)$ and $x_j=y_j$;\par
\textbf{EndWhile}\par
Output: the stabilized basis $\left\{h_i\right\}_{i=1}^n$ and unisolvent points $\left\{x_i\right\}_{i=1}^n$.
\end{algorithm}
Embedding Algorithm~\ref{alg:post} into the greedy loop gives the stabilized EIM (Algorithm~\ref{alg:stage}); if $\|r_n\|_\infty=0$ in Step~1, then $\mathbb{D}\subset X_{n-1}$ and the loop terminates.

\begin{algorithm}[!t]
\caption{Stabilized Empirical Interpolation Method}\label{alg:stage}
\setlength{\parindent}{0pt}
\setlength{\parskip}{1pt}
\setlength{\abovedisplayskip}{6pt plus 2pt minus 2pt}
\setlength{\belowdisplayskip}{6pt plus 2pt minus 2pt}
Input: a compact dictionary $\mathbb{D}\subset X$, an integer $N\geq 1$, and a threshold $\tau>1$;\par
Initialization: let $X_0=\{0\}$ and $\Pi_0:X\to X_0$ be the zero map;\par
\textbf{For} $n = 1 : N$\par
\hangindent=2em\hangafter=0 Step 1: select $f_n\in\mathbb{D}$ and set $r_n:=f_n-\Pi_{n-1}f_n$ such that
\[
\|r_n\|_\infty = \max_{f\in\mathbb{D}}\|f-\Pi_{n-1}f\|_\infty;
\]
\par\hangindent=2em\hangafter=0 Step 2: construct $X_n = \operatorname{span}\{f_1,\ldots,f_n\}$;\par
\hangindent=2em\hangafter=0 Step 3: select $x_n\in K$ such that
\[
|r_n(x_n)| = \max_{x\in K}|r_n(x)|;
\]
\par\hangindent=2em\hangafter=0 Step 4: let $\hat r_n:=r_n/r_n(x_n)$, $B_n=(\hat r_j(x_i))_{1\leq i,j\leq n}$, and\newline $(h_1,\ldots,h_n):=(\hat r_1,\ldots,\hat r_n)B_n^{-1}$;\par
\hangindent=2em\hangafter=0 Step 5: apply Algorithm~\ref{alg:post} to $\{h_1,\ldots,h_n\}$ and $\{x_1,\ldots,x_n\}$;\par
\hangindent=2em\hangafter=0 Step 6: define the interpolation $\Pi_n:X\to X_n$ as
\[
\Pi_n f = f(x_1)h_1 + \cdots + f(x_n)h_n;
\]
\par\textbf{EndFor}\par
Output: the empirical interpolation $\Pi_N:X\to X_N$.
\end{algorithm}

Since $r_n(x_n)\neq 0$ in Algorithm~\ref{alg:stage}, the matrix $B_n$ is nonsingular (lower triangular with unit diagonal if Step~5 is skipped), $\{\hat r_i\}_{i=1}^n$ is a basis of $X_n$, and $\{x_i\}_{i=1}^n$ is unisolvent on $X_n$. Each exchange in Step~5 replaces a node and updates the cardinal basis by an invertible transformation. Thus $X_n$ is unchanged and $\Pi_n$ is the projection onto $X_n$ that interpolates at the updated nodes.

\subsection{Exchange complexity and stability of S-EIM}\label{sec:bad-example}

Step~5 of Algorithm~\ref{alg:stage} may replace previously selected nodes. The following proposition establishes termination of the exchange loop and a linear upper bound for the Lebesgue constant.

\begin{proposition}\label{prop:termination}
Let $\tau>1$, and let Algorithm~\ref{alg:post} be applied to a cardinal basis $\{h_i\}_{i=1}^n$ of $X_n$ with unisolvent nodes $\{x_i\}_{i=1}^n\subset K$, and set $\widetilde\Lambda_n^{[0]}:=\sup_{x\in K}\sum_{i=1}^n|h_i(x)|$. Then Algorithm~\ref{alg:post} terminates after at most $n\log\widetilde\Lambda_n^{[0]}/\log\tau$ exchanges and satisfies
\begin{equation}\label{eq:linear-bound}
\max_{1\leq i\leq n}\|h_i\|_\infty \leq \tau, \qquad \Lambda_n = \widetilde\Lambda_n \leq \tau n.
\end{equation}
In particular, Step~5 of Algorithm~\ref{alg:stage} performs at most $n\log(2\tau n)/\log\tau$ exchanges at stage $n$.
\end{proposition}
\begin{proof}
Let $\{h_i^{[s]}\}_{i=1}^n$ and $\{x_i^{[s]}\}_{i=1}^n$ denote the basis and nodes after $s$ exchanges, and write $(h_1^{[s]},\ldots,h_n^{[s]})=(h_1^{[0]},\ldots,h_n^{[0]})T_s$ with $T_0=I_n$. Letting $\{e_i\}_{i=1}^n$ be the canonical basis of $\mathbb{R}^n$, Step~2 of Algorithm~\ref{alg:post} gives $T_{s+1}=T_s M_s$ with
\begin{align*}
  M_s e_j = h_j^{[s]}(y_j)^{-1}e_j, \qquad
  M_s e_i = e_i - \frac{h_i^{[s]}(y_j)}{h_j^{[s]}(y_j)}e_j \quad (i\neq j),
\end{align*}
so $\det M_s=h_j^{[s]}(y_j)^{-1}$, and since $|h_j^{[s]}(y_j)|>\tau$, we have
\begin{equation}\label{eq:determinant-identity}
|\det(T_{s+1}^{-1})| = |h_j^{[s]}(y_j)|\,|\det(T_s^{-1})| > \tau|\det(T_s^{-1})|.
\end{equation}
On the other hand, evaluating $(h_1^{[s]},\ldots,h_n^{[s]})=(h_1^{[0]},\ldots,h_n^{[0]})T_s$ at $\{x_\ell^{[s]}\}_{\ell=1}^n$ shows that $T_s^{-1}=\bigl(h_k^{[0]}(x_\ell^{[s]})\bigr)_{1\leq\ell,k\leq n}$, whose rows have $\ell^1$-norms at most $\widetilde\Lambda_n^{[0]}$. Hence \eqref{eq:determinant-identity} and Hadamard's inequality give
\begin{align*}
  \tau^s \leq |\det(T_s^{-1})| \leq \bigl(\widetilde\Lambda_n^{[0]}\bigr)^n,
\end{align*}
which bounds the number of exchanges. Upon termination, $\max_{1\leq i\leq n}\|h_i\|_\infty\leq\tau$ by the stopping criterion, and \eqref{eq:lebesgue} yields \eqref{eq:linear-bound}.

At stage $n$ of Algorithm~\ref{alg:stage}, the nodes $x_1,\ldots,x_{n-1}$ are inherited from stage $n-1$, whose cardinal basis $\{h_i'\}_{i=1}^{n-1}$ of $X_{n-1}$ satisfies $\|h_i'\|_\infty\leq\tau$ by \eqref{eq:linear-bound}. Since $r_n$ vanishes at $x_1,\ldots,x_{n-1}$ and $|r_n(x_n)|=\|r_n\|_\infty$, the cardinal basis of $X_n$ at $\{x_i\}_{i=1}^n$ is
\begin{align*}
  h_n^{[0]} = \frac{r_n}{r_n(x_n)}, \qquad
  h_i^{[0]} = h_i' - h_i'(x_n)\,h_n^{[0]} \quad (1\leq i\leq n-1),
\end{align*}
with $\|h_n^{[0]}\|_\infty=1$. Thus $\widetilde\Lambda_n^{[0]}\leq 1+2\tau(n-1)\leq 2\tau n$, which completes the proof.
\end{proof}

If $K$ is finite, \eqref{eq:determinant-identity} with $\tau=1$ still strictly increases $|\det(T_s^{-1})|$, so no node set can repeat; hence Algorithm~\ref{alg:post} also terminates for $\tau=1$ and gives $\widetilde\Lambda_n\leq n$.

\subsection{Entropy-based convergence analysis of S-EIM}\label{sec:seim-entropy}

We now use the linear Lebesgue bound to estimate the interpolation error. Let $A$ be a nonempty compact subset of a Banach space $X$, and let $B_X:=\{x\in X:\|x\|_X\leq 1\}$. For $n\in\mathbb{N}_+$, the $n$th \emph{dyadic entropy number} of $A$ is
\begin{equation}\label{eq:entropy-number}
  \varepsilon_n(A)_X
  :=\inf\left\{\varepsilon>0 : A\subseteq\bigcup_{j=1}^{2^n}(x_j+\varepsilon B_X)
  \text{ for some } x_1,\ldots,x_{2^n}\in X\right\}.
\end{equation}
The \emph{closed symmetric convex hull} of $A$ is
\begin{equation}\label{eq:convex-hull}
  \mathcal{K}_X(A):=\overline{\operatorname{conv}(A\cup(-A))}^{\,X}.
\end{equation}

\begin{theorem}[Entropy bound for S-EIM]\label{thm:seim-entropy}
Let $\mathbb{D}\subset X=C(K)$ be compact and let $\Pi_k$ be the interpolants generated by Algorithm~\ref{alg:stage} with a fixed threshold $\tau>1$. Then, for every $n\geq 1$,
\begin{equation}\label{eq:seim-entropy}
  E_{n-1}=\sup_{f\in\mathbb{D}}\|f-\Pi_{n-1}f\|_X
  \lesssim \tau^2 n^3\,\varepsilon_n(\mathcal{K}_X(\mathbb{D}))_X.
\end{equation}
In particular, if $\varepsilon_n(\mathcal{K}_X(\mathbb{D}))_X=o(n^{-3})$, then $E_n\to 0$ as $n\to\infty$.
\end{theorem}

\begin{proof}
After exact termination we keep the last interpolant, so it suffices to consider $E_{n-1}>0$. Let $\sigma_j:=\sup_{f\in\mathbb{D}}\operatorname{dist}_X(f,X_j)$. Since the spaces $X_j$ are nested, Step~1 and the projection property give, for $1\leq k\leq n$,
\[
  \sigma_{n-1}\leq \sigma_{k-1}\leq E_{k-1}
  =\|f_k-\Pi_{k-1}f_k\|_X
  \leq (1+\Lambda_{k-1})\operatorname{dist}_X(f_k,X_{k-1}).
\]
Taking the geometric mean over $k$, applying the entropy bound for the product of distances \cite[Lemma~3.1 and Theorem~3.2]{Li2025EIM}, and using $E_{n-1}\leq(1+\Lambda_{n-1})\sigma_{n-1}$, we obtain
\[
  E_{n-1}\leq (1+\Lambda_{n-1})
  \Bigl(\prod_{j=0}^{n-1}(1+\Lambda_j)\Bigr)^{1/n}
  \delta_{X,n}(n!|B_2^n|)^{1/n}\,\varepsilon_n(\mathcal{K}_X(\mathbb{D}))_X.
\]
Here $B_2^n$ is the Euclidean unit ball in $\mathbb{R}^n$, and $\delta_{X,n}\leq\sqrt n$ is the supremum of the Banach--Mazur distances of $n$-dimensional subspaces of $X$ to $\ell_2^n$. Proposition~\ref{prop:termination} gives $1+\Lambda_j\leq 1+\tau j\leq\tau n$ for $0\leq j<n$. Since $(n!|B_2^n|)^{1/n}\lesssim\sqrt n$ by Stirling's formula, \eqref{eq:seim-entropy} follows.
\end{proof}

\begin{remark}\label{rem:seim-history}
Barrault, Maday, Nguyen, and Patera \cite[Lemma~3.1 and Proposition~3.2]{BarraultMadayNguyen2004} proved that $E_n\leq(1+\Lambda_n)\sigma_n$ and $\Lambda_n\leq 2^n-1$ for classical EIM. These bounds alone cannot guarantee convergence when $\sigma_n$ decays algebraically. Maday, Nguyen, Patera, and Pau \cite[Theorem~2.4]{MadayNguyenPateraPau2009} showed that if nested $n$-dimensional spaces approximate the dictionary with error $O(e^{-\alpha n})$ for $\alpha>\log 4$, then $E_n=O(e^{-(\alpha-\log 4)n})$. For a fixed $n$, Eftang, Grepl, and Patera \cite{EftangGreplPatera2010} derived an a~posteriori bound using parametric derivatives, sampled errors, and $\Lambda_n$.

Maday, Mula, and Turinici \cite{MadayMulaTurinici2016} related the error of generalized EIM to the Kolmogorov $n$-width $d_n(\mathbb{D})_X$. For algebraically decaying widths, their general bound involves a recursively defined factor depending on the preceding Lebesgue constants. If the Lebesgue constants are nondecreasing, one of their estimates simplifies to
\[
  d_n(\mathbb{D})_X\lesssim n^{-s}\quad\Longrightarrow\quad
  E_n\lesssim (1+\Lambda_n)^3 n^{1-s},\qquad s>0.
\]
Li \cite{Li2025EIM} derived the entropy estimate used in the proof of Theorem~\ref{thm:seim-entropy} without assuming monotonicity of the Lebesgue constants. For classical EIM, substituting \eqref{eq:exp-bound} into this estimate still yields an exponential factor. S-EIM enforces $\Lambda_j\leq\tau j$ at every step. Thus convergence under the entropy condition of Theorem~\ref{thm:seim-entropy} is unconditional with respect to the Lebesgue constants. For example, $\varepsilon_n(\mathcal{K}_X(\mathbb{D}))_X\lesssim n^{-s}$ with $s>3$ gives $E_{n-1}\lesssim\tau^2 n^{3-s}$.
\end{remark}

\subsection{Exponential convergence for analytic dictionaries}\label{sec:seim-holomorphic}

We now consider a dictionary $\mathbb{D}=\{g_{\bm\mu}:\bm\mu\in[-1,1]^p\}\subset X$. For real-valued dictionaries, we take holomorphic extensions in the complexification of $X$. Let
\[
  d_r(\mathbb{D})_X:=\inf_{\dim Y\leq r}\sup_{g\in\mathbb{D}}\operatorname{dist}_X(g,Y)
\]
denote the Kolmogorov $r$-width of $\mathbb{D}$ in $X$. We use the following estimate for all the steps of S-EIM and for a subset of the steps of RS-EIM in Section~\ref{sec:randomized-method}.

\begin{lemma}\label{lem:distance-width}
Let $f_1,\ldots,f_n\in\mathbb{D}$, $X_0=\{0\}$, $X_k=\operatorname{span}\{f_1,\ldots,f_k\}$, and $M=\sup_{g\in\mathbb{D}}\|g\|_X<\infty$. For any $J\subseteq\{1,\ldots,n\}$ with $h:=|J|\geq 2$ and any integer $1\leq r<h$,
\begin{equation}\label{eq:distance-width}
  \min_{k\in J}\operatorname{dist}_X(f_k,X_{k-1})
  \leq h\,M^{r/h}\,d_r(\mathbb{D})_X^{\,1-r/h}.
\end{equation}
\end{lemma}
\begin{proof}
We follow the singular-value argument of \cite{DeVorePetrovaWojtaszczyk2013}. We may assume $f_i\notin X_{i-1}$ for each $i\in J$. By the Hahn--Banach theorem, choose $\ell_i\in X'$ of norm one with $\ell_i|_{X_{i-1}}=0$ and $\ell_i(f_i)=\operatorname{dist}_X(f_i,X_{i-1})$. The matrix $D=(\ell_i(f_j))_{i,j\in J}$ is upper triangular even when the indices in $J$ are nonconsecutive, since $f_j\in X_{i-1}$ for every $j<i$. Thus
\[
  \min_{k\in J}\operatorname{dist}_X(f_k,X_{k-1})\leq|\det D|^{1/h},\qquad \|D\|_2\leq hM.
\]
For any $\epsilon>0$, approximate the $f_j$ within $d_r(\mathbb{D})_X+\epsilon$ in a common subspace of dimension at most $r$. The resulting matrix has rank at most $r$ and differs from $D$ in spectral norm by at most $h(d_r(\mathbb{D})_X+\epsilon)$. This bounds the last $h-r$ singular values of $D$. Taking the product of the singular values and letting $\epsilon\downarrow0$ gives \eqref{eq:distance-width}.
\end{proof}

\begin{theorem}\label{thm:seim-holomorphic}
Suppose that $\bm\mu\mapsto g_{\bm\mu}$ extends holomorphically to an open neighborhood $\mathcal{U}\subset\mathbb{C}^p$ of $[-1,1]^p$. Let $\Pi_n$ be generated by Algorithm~\ref{alg:stage} with $\tau>1$. Then there exist constants $C,c>0$ independent of $n$ such that
\begin{equation}\label{eq:seim-holomorphic}
  E_n\leq C e^{-cn^{1/p}},\qquad n\in\mathbb{N}_+.
\end{equation}
\end{theorem}
\begin{proof}
Choose $\varrho>1$ such that the closed Bernstein polyellipse $\overline{\mathcal{E}_\varrho^p}$ lies in $\mathcal{U}$, where $\mathcal{E}_\varrho:=\{z\in\mathbb{C}:|z-1|+|z+1|<\varrho+\varrho^{-1}\}$. Substituting $\mu_j=(z_j+z_j^{-1})/2$ and applying Cauchy's integral formula on $|z_j|=\varrho$ in each variable, we obtain the bound $\|a_{\bm\nu}\|_X\lesssim\varrho^{-|\bm\nu|_1}$ for the multivariate Chebyshev coefficients $a_{\bm\nu}$ of $g_{\bm\mu}$. Truncating the expansion at total degree $s$ gives an $X$-valued polynomial $G_s$ such that, for some $C_1,C_2,a_1,a_2>0$,
\begin{equation}\label{eq:analytic-proxy}
  \eta_s:=\sup_{\bm\mu\in[-1,1]^p}\|g_{\bm\mu}-G_s(\bm\mu)\|_X\leq C_1 e^{-a_1s},
  \qquad d_r(\mathbb{D})_X\leq C_2 e^{-a_2r^{1/p}}.
\end{equation}
The first estimate follows by summing the tail with any $0<a_1<\log\varrho$. For the second, take the span of the coefficients of $G_s$ with $s=\lfloor r^{1/p}\rfloor-1$, since $\binom{p+s}{p}\leq(s+1)^p\leq r$.

Let $M:=\sup_{g\in\mathbb{D}}\|g\|_X$ and $\sigma_k:=\sup_{g\in\mathbb{D}}\operatorname{dist}_X(g,X_k)$. We may assume $E_n>0$. As in the proof of Theorem~\ref{thm:seim-entropy}, for $1\leq k\leq n$,
\[
  \sigma_n\leq\sigma_{k-1}\leq E_{k-1}
  =\|f_k-\Pi_{k-1}f_k\|_X
  \leq(1+\tau n)\operatorname{dist}_X(f_k,X_{k-1}).
\]
For $n\geq2$, applying Lemma~\ref{lem:distance-width} with $J=\{1,\ldots,n\}$ and $r=\lfloor n/2\rfloor$ yields
\[
  E_n\leq(1+\tau n)\sigma_n
  \leq (1+\tau n)^2 n\,M^{r/n}\,d_r(\mathbb{D})_X^{\,1-r/n}
  \lesssim n^3 e^{-a_2r^{1/p}/2}.
\]
Since $r\simeq n$, \eqref{eq:seim-holomorphic} follows after adjusting the constants.
\end{proof}

\section{Randomized S-EIM}\label{sec:randomized-method}

\subsection{The RS-EIM algorithm}\label{sec:randomized-alg}

For a parametrized dictionary $\mathbb{D}=\{g_{\bm\mu}:\bm\mu\in\mathcal{P}\}$ with $\mathcal{P}\subset\mathbb{R}^p$, Step~1 of Algorithm~\ref{alg:stage} requires solving the nonconvex maximization problem
\begin{align*}
  \max_{\bm\mu\in\mathcal{P}}\|g_{\bm\mu}-\Pi_{n-1}g_{\bm\mu}\|_\infty.
\end{align*}
A tensor grid with $q$ points in each parameter requires $q^p$ candidate evaluations \cite{ParkXuXu2024}.

To overcome this bottleneck, RS-EIM (Algorithm~\ref{alg:rs-eim}) modifies Step~1 of S-EIM. At iteration $n$, it draws an i.i.d.\ parameter batch from a probability measure $\pi$ on $\mathcal{P}$ and maximizes the residual over the resulting random subdictionary
\begin{align*}
  \widehat{\mathcal{P}}_n := \{\bm\mu_{n,1},\ldots,\bm\mu_{n,N_n}\}\overset{\text{i.i.d.}}{\sim}\pi, \qquad
  \widehat{\mathbb{D}}_n := \{g_{\bm\mu} : \bm\mu\in\widehat{\mathcal{P}}_n\}
\end{align*}
(cf.\ \cite{CohenDahmenDeVoreNichols2020,ParkXuXu2024}). Since Step~5 still invokes Algorithm~\ref{alg:post}, Proposition~\ref{prop:termination} and the linear Lebesgue bound \eqref{eq:linear-bound} remain valid. When $N_k=1$ at every step, the selected functions are independent random draws from the dictionary. The algorithm still selects the interpolation points by residual maximization and stabilizes them by point exchanges.

\begin{algorithm}[!htbp]
\caption{RS-EIM}\label{alg:rs-eim}
\setlength{\parindent}{0pt}
\setlength{\parskip}{1pt}
\setlength{\abovedisplayskip}{6pt plus 2pt minus 2pt}
\setlength{\belowdisplayskip}{6pt plus 2pt minus 2pt}
Input: a dictionary $\mathbb{D}=\{g_{\bm\mu}:\bm\mu\in\mathcal{P}\}\subset X$, a probability measure $\pi$ on $\mathcal{P}$, an integer $N\geq 1$, batch sizes $\{N_n\}_{n=1}^N\subset\mathbb{N}_+$, and a threshold $\tau>1$;\par
Initialization: let $X_0=\{0\}$ and $\Pi_0:X\to X_0$ be the zero map;\par
\textbf{For} $n = 1 : N$\par
\hangindent=2em\hangafter=0 Step 1: draw $\widehat{\mathcal{P}}_n=\{\bm\mu_{n,1},\ldots,\bm\mu_{n,N_n}\}$ i.i.d.\ from $\pi$ independently of all previous batches, form $\widehat{\mathbb{D}}_n:=\{g_{\bm\mu}:\bm\mu\in\widehat{\mathcal{P}}_n\}$, and select $f_n\in\widehat{\mathbb{D}}_n$ and set $r_n:=f_n-\Pi_{n-1}f_n$ such that
\[
\|r_n\|_\infty = \max_{f\in\widehat{\mathbb{D}}_n}\|f-\Pi_{n-1}f\|_\infty;
\]
\par\hangindent=2em\hangafter=0 Step 2: construct $X_n = \operatorname{span}\{f_1,\ldots,f_n\}$;\par
\hangindent=2em\hangafter=0 Step 3: select $x_n\in K$ such that
\[
|r_n(x_n)| = \max_{x\in K}|r_n(x)|;
\]
\par\hangindent=2em\hangafter=0 Step 4: let $\hat r_n:=r_n/r_n(x_n)$, $B_n=(\hat r_j(x_i))_{1\leq i,j\leq n}$, and\newline $(h_1,\ldots,h_n):=(\hat r_1,\ldots,\hat r_n)B_n^{-1}$;\par
\hangindent=2em\hangafter=0 Step 5: apply Algorithm~\ref{alg:post} to $\{h_1,\ldots,h_n\}$ and $\{x_1,\ldots,x_n\}$;\par
\hangindent=2em\hangafter=0 Step 6: define the interpolation $\Pi_n:X\to X_n$ as
\[
\Pi_n f = f(x_1)h_1 + \cdots + f(x_n)h_n;
\]
\par\textbf{EndFor}\par
Output: the RS-EIM interpolant $\Pi_N:X\to X_N$.
\end{algorithm}

\subsection{Exponential convergence for analytic dictionaries}\label{sec:randomized}

We consider the same dictionary $\mathbb{D}=\{g_{\bm\mu}:\bm\mu\in[-1,1]^p\}\subset X$ as in Section~\ref{sec:seim-holomorphic}. The next theorem shows that RS-EIM retains the rate in \eqref{eq:seim-holomorphic} with high probability.

\begin{theorem}\label{thm:randomized-seim}
Suppose that $\bm\mu\mapsto g_{\bm\mu}$ extends holomorphically to an open neighborhood $\mathcal{U}\subset\mathbb{C}^p$ of $[-1,1]^p$. Let $\tau>1$ and let RS-EIM draw all parameters independently and uniformly from $[-1,1]^p$ with arbitrary batch sizes $N_k\geq 1$. There exist constants $C,c,c_0>0$, independent of $n$ and the batch sizes, such that for every $n\in\mathbb{N}_+$,
\begin{equation}\label{eq:randomized-width}
  \mathbb{P}\!\left(E_n\leq C e^{-cn^{1/p}}\right)\geq 1-e^{-c_0n}.
\end{equation}
\end{theorem}
\begin{proof}
Let $M:=\sup_{g\in\mathbb{D}}\|g\|_X$ and let $G_s$, $\eta_s$, $a_1$, and $a_2$ be as in \eqref{eq:analytic-proxy}. Let $\sigma_k:=\sup_{g\in\mathbb{D}}\operatorname{dist}_X(g,X_k)$. By nestedness and \eqref{eq:linear-bound}, $\sigma_k$ is nonincreasing and $E_k\leq(1+\tau k)\sigma_k$. If $\sigma_k=0$, we keep $X_k$ and $\Pi_k$ fixed thereafter, so all subsequent errors vanish. Otherwise, choose $\ell\in X'$ vanishing on $X_k$ but nonzero on some $g\in\mathbb{D}$. The zero set of the nontrivial real-analytic function $\bm\mu\mapsto\ell(g_{\bm\mu})$ has measure zero, so the next pivot is nonzero almost surely.

Fix $\delta\in(0,1)$ sufficiently small that
\[
  b:=\operatorname{arcosh}\!\left(\frac{1+\delta^{1/p}}{1-\delta^{1/p}}\right)<\min\{a_1,a_2/2\}.
\]
For $n$ sufficiently large, set
\[
  h=\lfloor\delta n/2\rfloor,\qquad r=\lfloor h/2\rfloor,\qquad
  s=\lceil r^{1/p}\rceil,\qquad \beta=\tfrac12 e^{-sb}.
\]
Let $P$ be a polynomial of total degree at most $s$ on $[-1,1]^p$ with values in a Banach space $Y$, and set $M_P=\max_{\bm\mu}\|P(\bm\mu)\|_Y$. We claim that
\[
  \pi\bigl(\{\bm\mu:\|P(\bm\mu)\|_Y\geq\beta M_P\}\bigr)\geq\delta.
\]
This is immediate if $M_P=0$. Otherwise, choose a maximizer $\bm\mu^\star$ and a norm-one functional $\psi\in Y'$ with $\psi(P(\bm\mu^\star))=M_P$. Then $q=\operatorname{Re}\psi(P)$ is a real polynomial with $\max_{\bm\mu}|q(\bm\mu)|=M_P$. If $S=\{\bm\mu:\|P(\bm\mu)\|_Y<\beta M_P\}$ had $\pi(S)\geq1-\delta$, the multivariate Remez inequality \cite{BrudnyiGanzburg1973} would give
\[
  M_P\leq T_s\!\left(\frac{1+\delta^{1/p}}{1-\delta^{1/p}}\right)\sup_{\bm\mu\in S}|q(\bm\mu)|
  \leq \cosh(sb)\,\beta M_P\leq \tfrac12 M_P,
\]
a contradiction. Here $T_s$ is the Chebyshev polynomial of the first kind.

Let $\mathcal{F}_k$ denote the history through step $k$ and $q_{k-1}:X\to X/X_{k-1}$ the quotient map, so that $\|q_{k-1}g\|=\operatorname{dist}_X(g,X_{k-1})$. For $1\leq k\leq n$, call step $k$ successful if
\[
  \mathcal{A}_k:=\left\{\max_{\bm\mu\in\widehat{\mathcal{P}}_k}\|q_{k-1}G_s(\bm\mu)\|
  \geq\beta\max_{\bm\nu\in[-1,1]^p}\|q_{k-1}G_s(\bm\nu)\|\right\}
\]
occurs. Conditionally on $\mathcal{F}_{k-1}$, the polynomial $P=q_{k-1}G_s$ is fixed. By the preceding estimate and the independence of the samples,
\[
  \mathbb{P}(\mathcal{A}_k\mid\mathcal{F}_{k-1})\geq 1-(1-\delta)^{N_k}\geq\delta.
\]
Thus $\mathbb{E}[2^{-\mathbf{1}_{\mathcal{A}_k}}\mid\mathcal{F}_{k-1}]\leq 1-\delta/2$. For $S_n:=\sum_{k=1}^n\mathbf{1}_{\mathcal{A}_k}$, iterated conditioning and Markov's inequality give
\[
  \mathbb{P}(S_n<h)\leq 2^h\mathbb{E}[2^{-S_n}]
  \leq 2^h(1-\delta/2)^n\leq e^{-\delta n/8}.
\]

On $\{S_n\geq h\}$, let $J$ consist of the first $h$ successful indices. We may assume $\sigma_n>0$. For each $k\in J$, let $\widetilde{\bm\mu}_k$ attain the batch maximum in $\mathcal{A}_k$. The selection rule, \eqref{eq:linear-bound}, and \eqref{eq:analytic-proxy} yield
\begin{align}
  (1+\tau n)\operatorname{dist}_X(f_k,X_{k-1})
  &\geq \|(I-\Pi_{k-1})f_k\|_X
  \geq \|(I-\Pi_{k-1})g_{\widetilde{\bm\mu}_k}\|_X \nonumber\\
  &\geq \|q_{k-1}G_s(\widetilde{\bm\mu}_k)\|-\eta_s
  \geq \beta\sigma_n-(1+\beta)\eta_s, \label{eq:rand-pivot}
\end{align}
since $\max_{\bm\nu}\|q_{k-1}G_s(\bm\nu)\|\geq\sigma_{k-1}-\eta_s\geq\sigma_n-\eta_s$.

Applying Lemma~\ref{lem:distance-width} to the successful indices $J$ and using \eqref{eq:rand-pivot} and $E_n\leq(1+\tau n)\sigma_n$, we obtain
\begin{align*}
  E_n &\leq (1+\tau n)\left[(1+\beta^{-1})\eta_s+
  \beta^{-1}(1+\tau n)h\,M^{r/h}\,d_r(\mathbb{D})_X^{\,1-r/h}\right]\\
  &\lesssim n^3e^{bs}\left(e^{-a_1s}+e^{-a_2r^{1/p}/2}\right)
  \lesssim e^{-cn^{1/p}},
\end{align*}
where we used \eqref{eq:analytic-proxy}, $1-r/h\geq 1/2$, $r\simeq n$, $s=\lceil r^{1/p}\rceil$, and the choice of $b$. This proves \eqref{eq:randomized-width} with $c_0=\delta/8$ after enlarging $C$ to cover small $n$.
\end{proof}

\section{Applications to neural network PDE solvers}\label{sec:applications}

\subsection{Rational dictionaries and trial spaces}\label{sec:rational-dictionaries}

We apply S-EIM and RS-EIM to construct trial spaces for solving PDEs on a bounded Lipschitz domain $\Omega\subset\mathbb{R}^d$. Motivated by rational approximation and the rational EIM \cite{GopalTrefethen2019,LiLi2025REIM}, we consider products of Cauchy kernels with poles on circles enclosing the coordinate projections of $\overline{\Omega}$. For $c_i\in\mathbb{R}$ and $R_i>\max_{\bm x\in\overline{\Omega}}|x_i-c_i|$, let
\[
  \gamma_i(\mu_i):=c_i+R_i e^{\mathrm{i}\pi\mu_i},\qquad
  \phi_{\bm\mu}(\bm x):=\prod_{i=1}^d\bigl(x_i-\gamma_i(\mu_i)\bigr)^{-1},
  \qquad \bm\mu\in[-1,1]^d.
\]
Given a real-valued boundary multiplier $\varphi\in C(\overline{\Omega})$, we define the complex-valued functions $g_{\bm\mu}$ and the associated realified rational dictionary $\mathbb{D}_\varphi$ by
\begin{equation}\label{RationalDic}
  g_{\bm\mu}:=\varphi\phi_{\bm\mu},\qquad
  \mathbb{D}_\varphi:=\bigl\{\operatorname{Re}g_{\bm\mu},\operatorname{Im}g_{\bm\mu}:\bm\mu\in[-1,1]^d\bigr\}.
\end{equation}
Since the poles are uniformly separated from $\overline{\Omega}$, the map $\bm\mu\mapsto g_{\bm\mu}\in C(\overline{\Omega})$ extends holomorphically to a neighborhood of $[-1,1]^d$. Thus Theorems~\ref{thm:seim-holomorphic} and~\ref{thm:randomized-seim} apply to the complex dictionary $\{g_{\bm\mu}:\bm\mu\in[-1,1]^d\}$ with $p=d$. On a finite grid $K=\Sigma\subset\overline{\Omega}$, the corresponding interpolation error is measured in the maximum norm on $\Sigma$.

Applying Algorithm~\ref{alg:stage} or Algorithm~\ref{alg:rs-eim} to the complex dictionary, we select $n$ neurons $g_{\bm\mu_1},\ldots,g_{\bm\mu_n}$ and set
\[
  V_n:=\operatorname{span}_{\mathbb{R}}\{\operatorname{Re}g_{\bm\mu_j},\operatorname{Im}g_{\bm\mu_j}\}_{j=1}^n.
\]
For homogeneous Dirichlet conditions, taking $\varphi|_{\partial\Omega}=0$ ensures that every function in $V_n$ satisfies the boundary condition exactly. We may also select real basis functions directly from $\mathbb{D}_\varphi$ and enrich the trial space with known singular functions, as in Section~\ref{sec:num-lshape-3d}.

\subsection{EIM-based neural network solvers}\label{sec:eim-solver}

The functions selected by Algorithms~\ref{alg:stage} and~\ref{alg:rs-eim} can be used as the neurons of a single-hidden-layer network for solving PDEs. Consider the model problem
\begin{align*}
  \mathscr{L} u+\mathcal{N}(u) &= f \quad\text{in }\Omega,\\
  \mathcal{B}u &= g \quad\text{on }\partial\Omega,
\end{align*}
where $\mathscr{L}$ is a linear differential operator, $\mathcal{N}$ is a nonlinear operator, and $\mathcal{B}$ is a boundary operator. The EIM-based solver consists of an offline stage and an online stage. In the offline stage, we use Algorithm~\ref{alg:stage} or Algorithm~\ref{alg:rs-eim} to select neurons from a problem-adapted dictionary and construct a trial space $V_n$ as in Section~\ref{sec:rational-dictionaries}. The same trial space can be reused for different right-hand sides or time steps.

In the online stage, we fix a basis $\{\chi_j\}_{j=1}^{m_n}$ of $V_n$, where $m_n=\dim V_n$. Only the coefficients of $u_n=\sum_{j=1}^{m_n}c_j\chi_j$ are computed, either by the sampled least-squares problem
\begin{equation}\label{eq:discrete-lsq}
\min_{\substack{c_j\in\mathbb{R}\\ 1\leq j\leq m_n}}\sum_{i=1}^{N_c}\omega_i\bigl|\mathscr{L} u_n(\bm y_i) + \mathcal{N}(u_n)(\bm y_i) - f(\bm y_i)\bigr|^2 + \sum_{k=1}^{N_b}\omega_k^b\bigl|\mathcal{B}u_n(\bm z_k)-g(\bm z_k)\bigr|^2,
\end{equation}
where $\{(\bm y_i,\omega_i)\}_{i=1}^{N_c}\subset\Omega$ and $\{(\bm z_k,\omega_k^b)\}_{k=1}^{N_b}\subset\partial\Omega$ are interior and boundary collocation points and weights, or by the Galerkin method for symmetric coercive linear problems
\begin{align*}
  A(u_n,v_n)=\ell(v_n),\quad\forall v_n\in V_n,
\end{align*}
where $A(\cdot,\cdot)$ and $\ell$ denote the bilinear and linear forms of the weak formulation. In \eqref{eq:discrete-lsq}, the boundary term vanishes if $V_n$ satisfies the essential boundary conditions exactly; for variational nonlinear problems such as three-dimensional hyperelasticity (Section~\ref{sec:plate}), the coefficients minimize the discrete potential energy via Newton--Raphson iteration, whereas for time-dependent nonlinear problems ($\mathcal{N}\neq 0$), the offline spatial basis is reused across all time steps with an explicit or semi-implicit treatment of $\mathcal{N}$ (Section~\ref{sec:pde}). The PINN baselines in our experiments train the inner parameters and outer coefficients jointly. In our solvers, only the outer coefficients are determined online.

\section{Numerical experiments}\label{sec:numerics}

We first examine the effect of point exchanges on interpolation stability and compare RS-EIM with classical EIM in ten dimensions. We then test the PDE solvers of Section~\ref{sec:eim-solver} against PINNs and FNOs. We use $\tau=1.05$ for all point exchanges. In Figures~\ref{fig:lshape-galerkin}--\ref{fig:ns-cylinder}, EIM denotes the solver with S-EIM basis selection.

For the Poisson problems, we report the relative $L^2$ and $H^1$ errors
\begin{align*}
  e_{L^2}:=\|u_n-u_{\mathrm{ref}}\|_{L^2(\Omega)}/\|u_{\mathrm{ref}}\|_{L^2(\Omega)},\quad e_{H^1}:=\|u_n-u_{\mathrm{ref}}\|_{H^1(\Omega)}/\|u_{\mathrm{ref}}\|_{H^1(\Omega)}.
\end{align*}

\subsection{Effect of point exchanges on the Lebesgue constant}\label{sec:num-fixed}\label{sec:num-noise}\label{sec:offgrid}

In cases (i) and (ii), we fix the approximation space and apply Algorithm~\ref{alg:post} to the final EIM nodes for $n=4,8,\ldots,32$. In case (iii), we run the full S-EIM algorithm.

\begin{figure}[t]
\centering
\includegraphics[width=0.98\linewidth]{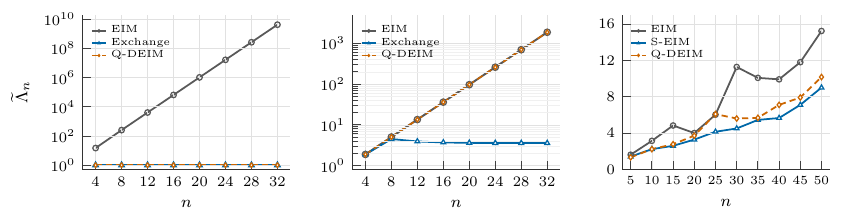}
\caption{Lebesgue constants $\widetilde\Lambda_n$ in cases (i)--(iii), from left to right. \emph{Exchange} denotes Algorithm~\ref{alg:post} applied to the final EIM nodes. S-EIM applies it at each step.}
\label{fig:rational-summary}
\end{figure}

\emph{(i)} On a discrete set $K=\{0,1,\ldots,n+1\}$ of $n+2$ points, we index the rows of the following matrix by $K$ and take the $n$ dictionary functions as the columns of
\[
\Phi = \begin{pmatrix}
1 & 1 & \cdots & 1 \\
1 & 0 & \cdots & 0 \\
-1 & 1 & \ddots & \vdots \\
\vdots & \ddots & \ddots & 0 \\
-1 & \cdots & -1 & 1 \\
-1 & -1 & \cdots & -1
\end{pmatrix} \in \mathbb{R}^{(n+2)\times n}.
\]
With ties resolved by choosing column $j$ and row $j$ at step $j$, classical EIM selects rows $1,\ldots,n$ and yields $\widetilde\Lambda_n=2^n-1$. A single exchange by Algorithm~\ref{alg:post} reduces $\widetilde\Lambda_n$ to $1$, the value also obtained by Q-DEIM (Figure~\ref{fig:rational-summary}, left).

\emph{(ii)} To test worst-case column-pivoted QR growth \cite{DrmacGugercin2016}, set $s:=\frac{24}{25}$, $c:=\frac{7}{25}$, $d_i:=s^{i-1}$, and $w_j:=1-\frac{j-1}{100n}$ ($1\leq i,j\leq n$). Define the weighted upper-triangular matrix $T=(T_{ij})_{1\leq i,j\leq n}$ by
\begin{align*}
T_{ij} = \begin{cases}
d_i w_i, & i=j,\\
-c\,d_i w_j, & i<j,\\
0, & i>j,
\end{cases}
\end{align*}
and let $Z:=[T,\;b]\in\mathbb{R}^{n\times(n+1)}$ with $b:=0.9\,d_n w_n e_n$, where $e_n$ is the $n$th canonical basis vector of $\mathbb{R}^n$. Taking $t:=1.1\|Z\|_2^2$, letting $F\in\mathbb{R}^{n\times n}$ be the Cholesky factor satisfying $FF^\top = t I_n - ZZ^\top$, and setting $k:=\lceil t/(0.86\,d_n w_n)^2\rceil$, we form the strictly orthonormal dictionary matrix 
\[
Q := t^{-1/2}\bigl[\,T,\; b,\; \underbrace{k^{-1/2}F,\ldots,k^{-1/2}F}_{k\text{ copies}}\,\bigr]^\top \in \mathbb{R}^{(n+1+kn)\times n}.
\]
Each padding row has $\ell^2$-norm less than $0.87\,d_n w_n/\sqrt{t}$. Classical EIM and Q-DEIM select the first $n$ rows and yield $\widetilde\Lambda_n\geq 0.9\,w_n(1+c)^{n-1}$ (Figure~\ref{fig:rational-summary}, middle). Algorithm~\ref{alg:post} makes no exchange at $n=4$ and one exchange for each $n=8,12,\ldots,32$. At $n=32$, this reduces $\widetilde\Lambda_n$ from $1{,}879.36$ to $3.58$.

\emph{(iii)} We consider the parametrized function on $\Omega=[0,1]^2$ with $\bm\mu=(\mu_1,\mu_2)\in\mathcal{P}=[-1,-0.01]^2$
\begin{equation}\label{eq:rational-dictionary}
g_{\bm\mu}(x,y) = \frac{1}{\sqrt{(x-\mu_1)^2 + (y-\mu_2)^2}},
\end{equation}
where we sample $\mathcal{P}$ on a $25\times25$ uniform grid and select interpolation points from a $33\times33$ Chebyshev--Lobatto grid in $\Omega$. We estimate $\widetilde\Lambda_n$ on a separate set of Sobol points. S-EIM gives the smallest estimate of the three methods for $n=10,15,\ldots,50$ (Figure~\ref{fig:rational-summary}, right).

\subsection{RS-EIM in high dimensions}\label{sec:num-highd-interp}\label{sec:num-poisson10d}

In both ten-dimensional tests, standard EIM searches a fixed tensor grid of $q^{10}$ equispaced interior points ($q=2,3$) without point exchanges. At step $k$, RS-EIM draws $N_k=\lceil Ak\rceil$ parameter vectors independently and uniformly from the parameter domain, with $A=0.5,2,8$. Both methods use the same spatial grid $\Sigma$ of $1{,}024$ scrambled Sobol points. We report medians over ten paired seeds for RS-EIM.

\begin{figure}[t]
\centering
\includegraphics[width=0.58\linewidth]{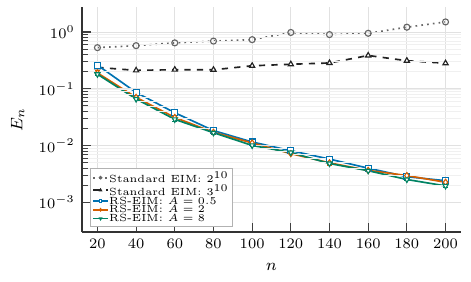}
\caption{Interpolation error $E_n$ on the $10$D Gaussian dictionary for standard EIM and RS-EIM.}
\label{fig:highd-interp}
\end{figure}

\paragraph{High-dimensional empirical interpolation}
We consider the $10$D anisotropic Gaussian kernel on $\Omega=[0,1]^{10}$,
\[
g_{\bm\mu}(\bm x)=\exp\!\left(-\sum_{j=1}^{10} 5\cdot 3^{-(j-1)}(x_j-\mu_j)^2\right), \qquad \bm\mu=(\mu_1,\ldots,\mu_{10})\in\mathcal{P}:=[0,1]^{10}.
\]
We estimate the maximum-norm error $E_n$ in \eqref{eq:eim-error} on $\Sigma$ using $4{,}096$ held-out Sobol parameters. Figure~\ref{fig:highd-interp} shows that the median RS-EIM error decreases with $n$ for each $A$. At $n=200$, it ranges from $1.95\times10^{-3}$ to $2.41\times10^{-3}$, compared with $1.50$ and $2.82\times10^{-1}$ for standard EIM with $q=2$ and $3$, respectively. Even with $A=8$, RS-EIM uses only $1.4\%$ of the candidate evaluations of standard EIM with $q=3$ and takes $1.7\,\mathrm{s}$ instead of $6.8\,\mathrm{s}$ on the same GPU.

\paragraph{Ten-dimensional Poisson equation}
Next, on $\Omega=(0,1)^{10}$, we consider the ten-dimensional Poisson problem
\begin{align*}
-\Delta u &= f \quad\text{in }\Omega,\\
u &= 0 \quad\text{on }\partial\Omega.
\end{align*}
We use the boundary-conforming multiplier $\varphi(\bm x)=\prod_{j=1}^{10}x_j(1-x_j)$ and the complex Cauchy-circle dictionary $\{\varphi\phi_{\bm\mu}\}$ associated with \eqref{RationalDic}, with
\begin{equation}\label{eq:poisson10d-dictionary}
\gamma_j(\mu_j)=\tfrac12+1.8\,e^{\mathrm{i}\pi \mu_j},\qquad \mu_j\in[-1,1],\quad 1\leq j\leq 10.
\end{equation}
We set $f=-\Delta u$ with $u(\bm x)=\varphi(\bm x)\exp\bigl(\tfrac14\sum_{j=1}^{10}x_j\bigr)$. For each method, the real and imaginary parts of the $n$ selected atoms give $2n$ trial functions. We compute their coefficients by solving \eqref{eq:discrete-lsq} with unit weights at $8{,}192$ interior points and evaluate the errors on a separate Sobol grid.

\begin{figure}[!htbp]
\centering
\includegraphics[width=0.96\linewidth]{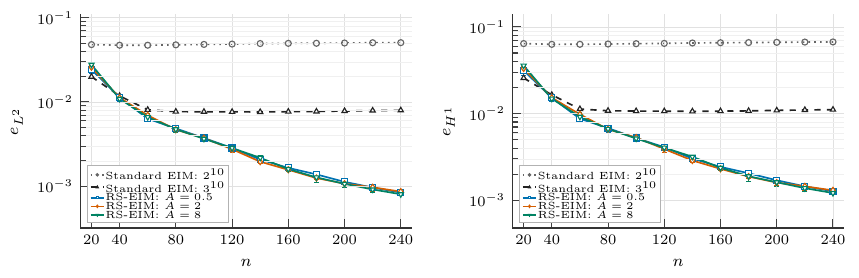}
\caption{Errors of the $10$D Poisson equation: relative $L^2$ error (left) and relative $H^1$ error (right).}
\label{fig:poisson10d-fresh}
\end{figure}

In Figure~\ref{fig:poisson10d-fresh}, the errors of standard EIM stagnate for $n\geq 60$ on both parameter grids. For all three batch sizes, the median errors of RS-EIM decrease monotonically, reaching $e_{L^2}<9\times10^{-4}$ and $e_{H^1}<1.4\times10^{-3}$ at $n=240$.

\begin{remark}\label{rem:poisson10d-linear-budget}
Theorem~\ref{thm:randomized-seim} gives the same error bound for all batch sizes, but the observed errors at fixed $n$ can differ. In a separate test on the Gaussian dictionary over five seeds, increasing $N_k$ from $k$ to $k^2$ reduces the median $E_{200}$ from $2.20\times10^{-3}$ to $1.95\times10^{-3}$ but increases the median runtime from $1.08$ to $15.85$ seconds. This trade-off motivates our choice of linear batch sizes.
\end{remark}

\subsection{Poisson equation on an L-shaped domain}\label{sec:num-lshape-3d}

On the L-shaped domain $\Omega=(-1,1)^2\setminus([0,1]\times[-1,0])$, we consider the Poisson equation
\begin{align*}
-\Delta u &= 1 \quad\text{in }\Omega,\\
u &= 0 \quad\text{on }\partial\Omega.
\end{align*}
We measure the errors against an adaptive $P_2$ finite element solution.

To enforce the boundary condition, we use the $R$-functions $a\wedge_0 b:=a+b-\sqrt{a^2+b^2}$ and $a\vee_0 b:=a+b+\sqrt{a^2+b^2}$ \cite{Shapiro2007} to construct the multiplier
\[
\varphi(x,y) := \bigl(((x+1)\wedge_0(1-x))\wedge_0((y+1)\wedge_0(1-y))\bigr) \wedge_0 \bigl((-x)\vee_0 y\bigr),
\]
which is positive in $\Omega$ and vanishes on $\partial\Omega$. At distance $r$ from the re-entrant corner, $\Delta\varphi=r^{-1}+O(1)$ as $r\to0$, so $\Delta(\varphi\phi_{\bm\mu})\notin L^2(\Omega)$. We therefore use the Galerkin formulation, which requires only $H_0^1$-conformity.

In polar coordinates $(r,\theta)$ about the corner, $0<\theta<3\pi/2$, the solution admits the decomposition \cite{Grisvard2011}
\[
u = c_1 S + u_{\mathrm{reg}}, \qquad S(x,y) := (1-x^2)(1-y^2)r^{2/3}\sin\!\left(\tfrac{2}{3}\theta\right), \quad u_{\mathrm{reg}}\in H^2(\Omega),
\]
where the cutoff ensures $S|_{\partial\Omega}=0$. Following \cite{StrangFix2008}, we include $S$ as the first basis function. S-EIM selects $n$ further functions from the realified product-Cauchy dictionary $\mathbb{D}_\varphi$ on a corner-graded Chebyshev--Lobatto grid. We solve the Galerkin problem in the resulting $(n+1)$-dimensional space using graded Gauss--Legendre quadrature.

The rational PINN \cite{EYu2018DeepRitz,Raissi2019PINN,Boulle2020RationalNN} uses the same multiplier, singular function, and quadrature. We train the coefficient of $S$ and the weights and exterior poles of $n/2$ complex product-Cauchy neurons jointly by minimizing the discrete Ritz energy.

\begin{figure}[t]
\centering
\includegraphics[width=0.90\linewidth]{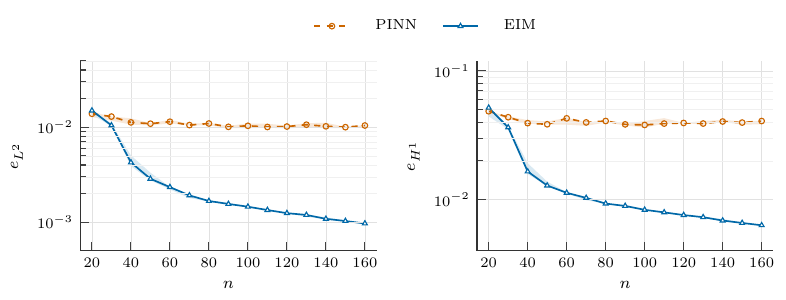}
\caption{Errors of L-shaped Poisson: relative $L^2$ error (left) and relative $H^1$ error (right).}
\label{fig:lshape-galerkin}
\end{figure}

Figure~\ref{fig:lshape-galerkin} shows the median errors over five seeds. At $n=160$, S-EIM gives $e_{L^2}=9.71\times10^{-4}$ and $e_{H^1}=6.32\times10^{-3}$, compared with $1.04\times10^{-2}$ and $4.08\times10^{-2}$ for the PINN trained with Adam. The median time is $0.69\,\mathrm{s}$ for S-EIM, including both offline selection and the online solve, and $38.4\,\mathrm{s}$ for PINN training.

\subsection{Incompressible Navier--Stokes equations}\label{sec:pde}

We test S-EIM on a periodic vorticity problem \cite{LiKovachkiAzizzadenesheli2021FNO} and on unsteady flow past a cylinder \cite{SchaferTurek1996}.

\paragraph{Two-dimensional periodic Navier--Stokes equations}
Following \cite[Section~5.3]{LiKovachkiAzizzadenesheli2021FNO}, on $\mathbb{T}^2=[0,1)^2$ we consider the vorticity--streamfunction system
\begin{align*}
\partial_t w + \bm u\cdot\nabla w &= \nu\Delta w + f, &
-\Delta\psi &= w, &
\bm u &= (\partial_y\psi,-\partial_x\psi)^\top,
\end{align*}
with $f(x,y)=0.1\bigl(\sin(2\pi(x+y))+\cos(2\pi(x+y))\bigr)$ and Gaussian random initial data $w_0\sim\mathcal{N}\bigl(0,\,7^{3/2}(-\Delta+49I)^{-2.5}\bigr)$. Starting from $w(\cdot,10)$, we integrate to $T$ for $(\nu,T)=(10^{-3},50)$, $(10^{-4},30)$, and $(10^{-5},20)$. We compute reference trajectories with a $256\times256$ dealiased pseudospectral solver. We report the relative $L^2$ vorticity error on a $64\times64$ grid at times $11,\ldots,T$, averaged over three independent trajectories.

We form a periodic rational dictionary from $2{,}048$ isotropic kernels $(\alpha^2+s_x^2+s_y^2)^{-1}$ and $2{,}048$ tensor kernels $((\alpha_x^2+s_x^2)(\alpha_y^2+s_y^2))^{-1}$, where $s_x=\sin(\pi(x-c_x))$ and $s_y=\sin(\pi(y-c_y))$. We use Sobol centers $(c_x,c_y)\in[0,1)^2$ and log-uniform widths in $[0.18,0.95]$. After subtracting the mean of each kernel, we use S-EIM on the $64\times64$ grid to select a common basis of $n$ functions for all viscosities and initial data.

We discretize in space by a skew-symmetric Galerkin method and in time by a fourth-order integrating factor Runge--Kutta method. We compare with Fourier Galerkin at the same number of degrees of freedom, a periodic rational PINN with $n$ space-time neurons trained separately for each trajectory \cite{Boulle2020RationalNN}, and the FNO-2D and FNO-3D results in \cite[Table~1]{LiKovachkiAzizzadenesheli2021FNO}.

\begin{figure}[t]
\centering
\includegraphics[width=0.98\linewidth]{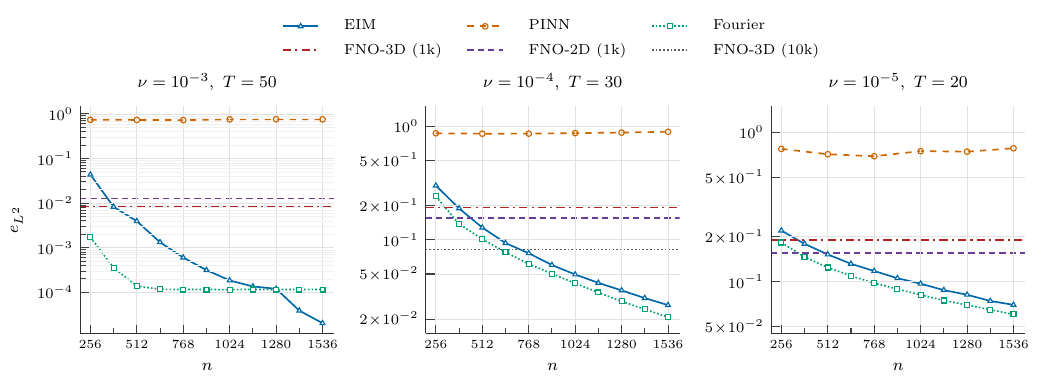}
\caption{Errors of $2$D periodic Navier--Stokes: $\nu=10^{-3}$ (left), $\nu=10^{-4}$ (middle), and $\nu=10^{-5}$ (right).}
\label{fig:ns-periodic}
\end{figure}

Figure~\ref{fig:ns-periodic} shows that the S-EIM errors closely follow those of Fourier Galerkin. At $n=1{,}536$, S-EIM gives smaller errors than the PINN and the reported FNO models for all three viscosities. For example, at $\nu=10^{-5}$, the relative error is $6.99\%$ for S-EIM, $6.03\%$ for Fourier Galerkin, $78.2\%$ for the PINN, and $15.6\%$ for FNO-2D. S-EIM takes $135.4\,\mathrm{s}$ to select the basis once. At this viscosity, online integration takes $1.04\,\mathrm{s}$ per trajectory and PINN training takes $94.0\,\mathrm{s}$ on the same GPU.

\paragraph{Unsteady flow past a cylinder}
Next, on the nonperiodic channel $\Omega=(0,2.2)\times(0,0.41)\setminus\overline{B_{0.05}(\bm x_c)}$ with $\bm x_c=(0.2,0.2)$ \cite{SchaferTurek1996}, we consider the unsteady incompressible Navier--Stokes equations for the velocity $\bm u=(u,v)^\top$ and pressure $p$,
\begin{alignat*}{2}
&\partial_t\bm u - \nu\Delta\bm u + (\bm u\cdot\nabla)\bm u + \nabla p = \bm 0, \quad \nabla\cdot\bm u=0, &\qquad &\text{in }\Omega\times(t_0,t_1],\\
&\bm u = \bigl(4U_m y(H-y)/H^2,\,0\bigr)^\top, &\qquad &\text{on }\{x=0\},\\
&\bm u = \bm 0, &\qquad &\text{on }\partial\Omega\setminus(\{x=0\}\cup\{x=2.2\}),\\
&(-p\bm I+\nu\nabla\bm u)\bm n = \bm 0, &\qquad &\text{on }\{x=2.2\},
\end{alignat*}
where $\bm n$ is the outward unit normal, $H=0.41$, and $U_m=1.5$. We take $\mathrm{Re}:=\bar U D/\nu\in\{100,200,400\}$, with mean inflow velocity $\bar U=2U_m/3=1$ and cylinder diameter $D=0.1$. Starting from a developed vortex-shedding state, we compute reference solutions over $t_1-t_0=0.70\,\mathrm{s}$ using curved $Q_2$--$Q_1$ Taylor--Hood elements.

We partition $\Omega$ into six overlapping subdomains and enforce the Dirichlet conditions by local boundary multipliers. S-EIM selects $n=2{,}440$ analytic and localized rational basis functions across the subdomains. We use IMEX-BDF2 time stepping with $C^1$ coupling on the overlaps. At $\mathrm{Re}=100$, we also train two boundary-conforming PINNs \cite{Boulle2020RationalNN} over the same time interval. The first uses a single hidden layer with $1{,}600$ real rational basis functions in space and time. The second uses four hidden layers of width $64$ with trainable pole-free rational activations of type $(3,2)$.

\begin{figure}[t]
\centering
\includegraphics[width=0.96\linewidth]{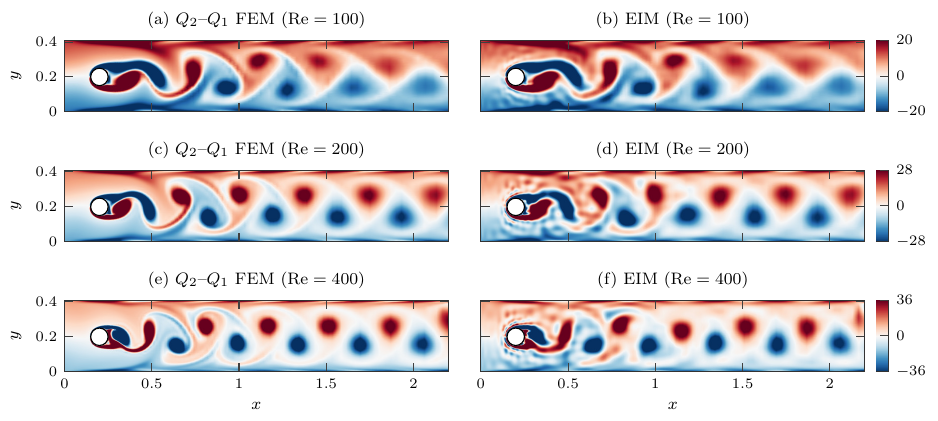}
\caption{Vorticity fields for unsteady flow past a cylinder at $\mathrm{Re}=100,200,400$.}
\label{fig:ns-cylinder}
\end{figure}

Figure~\ref{fig:ns-cylinder} compares the vorticity $w=\partial_x v-\partial_y u$ at $t=t_1$. S-EIM captures vortex shedding at $\mathrm{Re}=100,200,400$, with relative space-time $L^2$ velocity errors of $1.88\%$, $4.53\%$, and $7.70\%$, respectively. The Strouhal number errors are below $3\%$. At $\mathrm{Re}=100$, neither PINN sustains vortex shedding. Their respective velocity errors are $33.6\%$ and $28.9\%$. In this case the total S-EIM runtime is $56.1\,\mathrm{s}$, less than a tenth of the training time for either PINN.

\subsection{Three-dimensional hyperelasticity}\label{sec:plate}

The cantilever occupies $\Omega=(0,L_x)\times(-H_y,H_y)\times(-H_z,H_z)$ in the reference configuration, with $L_x=1.5$ and $H_y=H_z=0.25$. We denote the material coordinates by $\bm X=(X_1,X_2,X_3)^\top$.

For a compressible Neo--Hookean material \cite{BonetWood2008}, the equilibrium equations are
\begin{alignat*}{2}
-\nabla\cdot\bm P(\bm F) &= \bm 0, &\qquad &\text{in }\Omega,\\
\bm u &= \bm 0, &\qquad &\text{on }\Gamma_D := \{X_1=0\}\cap\partial\Omega,\\
\bm P(\bm F)\bm N &= \bm t, &\qquad &\text{on }\Gamma_T := \{X_1=L_x\}\cap\partial\Omega,\\
\bm P(\bm F)\bm N &= \bm 0, &\qquad &\text{on }\partial\Omega\setminus(\Gamma_D\cup\Gamma_T),
\end{alignat*}
where $\bm N$ is the outward unit normal on $\partial\Omega$, $\bm F:=\bm I+\nabla\bm u$, $J:=\det\bm F>0$, and the first Piola--Kirchhoff stress $\bm P(\bm F):=\partial W/\partial\bm F=\mu(\bm F-\bm F^{-\top})+\lambda(\ln J)\bm F^{-\top}$ derives from
\begin{align*}
W(\bm F) := \frac{\mu}{2}\bigl(\operatorname{tr}(\bm F^\top\bm F)-3\bigr) - \mu\ln J + \frac{\lambda}{2}(\ln J)^2,
\end{align*}
with Lam\'e parameters $\mu=E/(2(1+\nu))$ and $\lambda=E\nu/((1+\nu)(1-2\nu))$, where $E=1$ is Young's modulus and $\nu=0.3$ is Poisson's ratio. The end traction $\bm t(X_2,X_3):=(0,\,-0.016-0.14X_3,\,0.14X_2)^\top$ induces large finite-strain bending and torsion, and equilibrium minimizes the total potential energy
\begin{align*}
\mathcal{E}(\bm u) := \int_\Omega W(\bm I+\nabla\bm u)\,\mathrm{d}\bm X - \int_{\Gamma_T}\bm t\cdot\bm u\,\mathrm{d}S.
\end{align*}
We use a graded $Q_2$ hexahedral finite element solution $(\bm u_{\mathrm{ref}},\bm P_{\mathrm{ref}})$ as reference. On a separate quadrature grid, we evaluate the relative displacement and stress errors
\begin{align*}
  e_u := \|\bm u_n-\bm u_{\mathrm{ref}}\|_{L^2(\Omega)}/\|\bm u_{\mathrm{ref}}\|_{L^2(\Omega)},\qquad
  e_P := \|\bm P(\bm F_n)-\bm P_{\mathrm{ref}}\|_{L^2(\Omega;F)}/\|\bm P_{\mathrm{ref}}\|_{L^2(\Omega;F)},
\end{align*}
where $\bm F_n:=\bm I+\nabla\bm u_n$ for the numerical displacement $\bm u_n$, and $\|\bm\tau\|_{L^2(\Omega;F)}:=\bigl(\int_\Omega \|\bm\tau(\bm X)\|_F^2\,\mathrm{d}\bm X\bigr)^{1/2}$ with $\|\cdot\|_F$ denoting the pointwise Frobenius norm.

We enforce $\bm u|_{\Gamma_D}=\bm 0$ via the multiplier $\varphi(\bm X):=X_1/L_x$ and apply the three-dimensional complex Cauchy-circle dictionary $\{\varphi\phi_{\bm\theta}\}$ associated with \eqref{RationalDic}, parametrized by $\bm\theta=(\theta_1,\theta_2,\theta_3)\in[-1,1]^3$:
\begin{align*}
\gamma_1(\theta_1) = \tfrac{L_x}{2} + 2.6\tfrac{L_x}{2}\,e^{\mathrm{i}\pi \theta_1},\qquad
\gamma_2(\theta_2) = 2.6H_y\,e^{\mathrm{i}\pi \theta_2},\qquad
\gamma_3(\theta_3) = 2.6H_z\,e^{\mathrm{i}\pi \theta_3}.
\end{align*}
In the offline stage, RS-EIM selects $n=20,40,\ldots,200$ complex atoms on $2{,}048$ Sobol points with $N_k=\max(20,8k)$. In the online stage, we minimize the discrete potential energy by Newton--Raphson iteration at each load step.

The energy-based PINN \cite{EYu2018DeepRitz,Samaniego2020CMAME,Boulle2020RationalNN} uses the same multiplier, quadrature, and energy functional. We jointly train the exterior poles and complex vector weights of its $n$ product-Cauchy neurons.

\begin{figure}[t]
\centering
\includegraphics[width=0.90\linewidth]{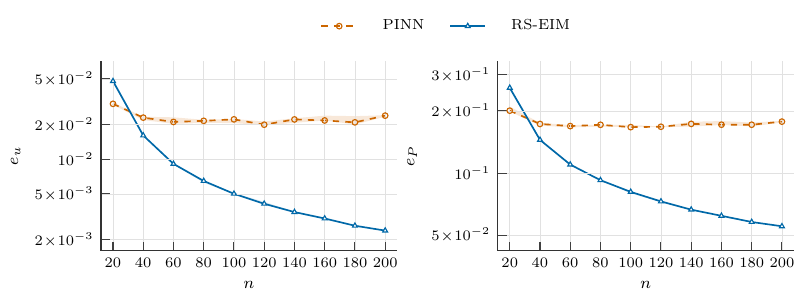}
\caption{Errors of $3$D hyperelasticity: relative displacement error $e_u$ (left) and relative stress error $e_P$ (right).}
\label{fig:plate-errors}
\end{figure}

\begin{figure}[t]
\centering
\includegraphics[width=0.92\linewidth]{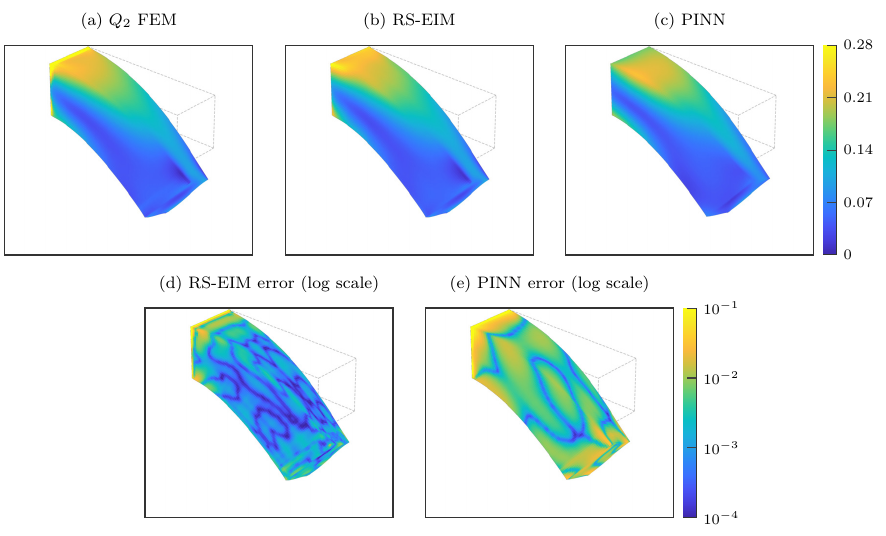}
\caption{Cauchy von Mises stress and pointwise errors on the deformed $3$D cantilever ($n=200$).}
\label{fig:plate-stress}
\end{figure}

Figure~\ref{fig:plate-errors} shows the median errors over five seeds. For $n\geq40$, RS-EIM gives smaller displacement and stress errors than the PINN. Figure~\ref{fig:plate-stress} compares the stress fields at $n=200$. On the same GPU, the median total times are $19.4\,\mathrm{s}$ for RS-EIM and $25.6\,\mathrm{s}$ for PINN training at $n=200$.

\FloatBarrier
\section{Conclusion}\label{sec:conclusion}

We have developed S-EIM and RS-EIM for approximating parametrized functions. Both methods retain nested approximation spaces and allow point exchanges, which ensure $\Lambda_n\leq\tau n$. Under mild decay of dictionary entropy, S-EIM converges without further assumptions on the Lebesgue constants. For analytically parametrized dictionaries, S-EIM converges exponentially. RS-EIM attains the same rate with high probability even when it samples only one parameter vector per step. Future work includes extensions to generalized empirical interpolation and a rigorous error analysis of the associated PDE solvers.



\Needspace{8\baselineskip}
\begingroup
\interlinepenalty=10000

\endgroup

\end{document}